\pdfoutput=1
\documentclass[11pt,reqno]{amsart}

\usepackage[a4paper,margin=28mm]{geometry}
\usepackage{amsmath,amssymb,booktabs,array,longtable,placeins}
\usepackage[T1]{fontenc}
\usepackage{lmodern}
\usepackage{tcolorbox,fancyvrb}
\newtcolorbox{Mtwo}{colback=gray!4,colframe=gray!55,boxrule=.4pt,
  arc=1mm,left=2mm,right=2mm,top=1.6mm,bottom=1.6mm,fontupper=\footnotesize}
\newcommand{\Minput}[1]{\par\noindent\texttt{i#1 :}\enspace}
\newcommand{\Moutput}[1]{\par\smallskip\noindent\texttt{o#1 =}\enspace}
\usepackage[hidelinks]{hyperref}
\newcommand{\PP}{\mathbb P}
\newcommand{\B}{\PP^2\!\times\!\PP^2}
\newcommand{\OO}{\mathcal O}
\newcommand{\II}{\mathcal I}
\newcommand{\V}{\mathcal V}
\hypersetup{pdftitle={Rational surfaces in Verra fourfolds and their associated K3 surfaces},
pdfauthor={Giovanni Staglianò}}
\newcommand{\F}{\mathcal F}
\DeclareMathOperator{\Bl}{Bl}
\DeclareMathOperator{\Pic}{Pic}
\newtheorem{theorem}{Theorem}
\newtheorem{proposition}[theorem]{Proposition}
\newtheorem{corollary}[theorem]{Corollary}
\newtheorem{lemma}[theorem]{Lemma}
\makeatletter
\def\LT@makecaption#1#2#3{\LT@mcol\LT@cols c{\hbox to\z@{\hss\parbox[t]\linewidth{\@makecaption{#2}{#3}\vskip\abovecaptionskip}\hss}}}
\makeatother
\newcommand{\NumKthreeModels}{51}

\newcommand{\NumOddMultisections}{25}
\newcommand{\NumOddDivisorial}{22}
\title[Rational surfaces in Verra fourfolds]{Rational surfaces in Verra fourfolds\\and their associated K3 surfaces}
\author{Giovanni Staglian\`o}
\address{Dipartimento di Matematica e Informatica, Universit\`a degli Studi di Catania,
Viale A. Doria 5, 95125 Catania, Italy}
\email{giovanni.stagliano@unict.it}
\thanks{The author is partially supported by the PRIN 2022 project ``Unirationality, Hilbert schemes, and singularities'' (MUR, DD n.~104/2022 and DD n.~1401/2024; CUP E53C24002310006).}
\date{}
\begin{document}
\begin{abstract}
Two plane linear systems and a section of their tensor product determine a rational surface in the cone over $\B$. We use these data to construct families of Verra fourfolds containing such surfaces as rational sections of a quadric fibration, together with the corresponding components of the Hilbert scheme. Among the $51$ plane presentations studied here, $46$ give divisors in the moduli space of Verra fourfolds, and their marked discriminants are all the multiples of four from $16$ to $68$. Together with their images under the exchange of the two projections, they give at least twenty-two distinct unirational divisors of rational Verra fourfolds with ordered projections, while the associated double planes vary in at least twelve divisors of degree-two K3 surfaces. The two lines through a point of the section yield an explicit class on the associated double plane, orthogonal to its polarization and of square $-d/2$, where $d$ is the marked discriminant. In $21$ divisorial presentations both quadric fibrations admit rational sections. Finally, the inverse maps lead to explicit polarized K3 surfaces for all $51$ presentations of the catalogue.
\end{abstract}
\maketitle

\section{Introduction}

A Verra fourfold has two fibrations in quadric surfaces over the plane, and a rational section of either of them makes the fourfold rational. Finding such a section amounts to finding a surface in a fourfold which is not given in advance. Our approach starts from two linear systems on a blow-up of the plane. They define a surface in $\B$, a further section lifts it to the cone over the Segre embedding, and the quadrics through this lift form a linear system. In this way the surface comes with a family of Verra fourfolds containing it. Moreover, the two lines through the point of the surface on a general quadric fibre lead from the same plane data to a K3 surface.

Write $\V$ for the moduli space of smooth Verra fourfolds with ordered projections, and $\F_2$ for the moduli space of degree-two polarized K3 surfaces. A point of $\V$ is a double cover $X\to P=\B$ with smooth branch divisor of bidegree $(2,2)$. We denote its two quadric surface fibrations by $\pi_i$ and put $h_i=\pi_i^*\OO_{\PP^2}(1)$. For a surface $S\subset X$, its \emph{marked discriminant} is
\[
 d=-\det\langle h_1^2,h_1h_2,h_2^2,[S]\rangle.
\]
A fourfold can carry several such markings. Our moduli statements are over $\mathbb C$.

\begin{theorem}\label{main}
Let $\tau$ be one of the 51 plane presentations in Tables~\ref{cat1} and~\ref{cat2}, and let $\V_\tau$ be the closure in $\V$ of the locus of smooth Verra fourfolds containing the lifts of general plane data of type $\tau$. Here the points, both plane maps and the lift vary on the open set where the restriction of quadrics has maximal rank.
\begin{enumerate}
\item The surfaces of type $\tau$ fill a dense open subset of a unirational component of $\operatorname{Hilb}(V)$, where $V$ is the cone over the Segre fourfold. The locus $\V_\tau$ is irreducible and unirational. Its general member contains such a surface as a rational section of a quadric fibration. For the 46 rows with $b_\tau=1$ the locus is a divisor. Their marked discriminants are $16,20,\ldots,68$.
\item Choose a projection for which the displayed surface is a rational section. The associated K3 surface $K$ is the double plane branched over the discriminant sextic of this projection. For a general fourfold in the family, $K$ carries explicitly constructed classes $D,\gamma$ with
\[
 D^2=2,\qquad D\gamma=0,\qquad \gamma^2=-d/2.
\]
The lines of the quadric fibres through the section give both a birational parametrization of $X$ and a model of $K$. For $k$ sufficiently large, $|\gamma+kD|$ gives a smooth projective model in which the hyperplane class and $D$ span a lattice of determinant $-d$.
\item Each of the 46 divisorial presentations also gives a unirational divisor in $\F_2$. The catalogue with the indicated order of the projections gives at least eighteen distinct divisors in $\V$ and at least twelve in $\F_2$. Including the images under exchange of the two projections gives at least twenty-two distinct divisors in $\V$.
\end{enumerate}
\end{theorem}

The integer $b_\tau$ is a computed upper bound on codimension. The other bounds are four for ID~14, three for IDs~32 and~48, and two for IDs~40 and~51. The number 46 counts presentations. On the fourfold side the order of the projections matters. For example, IDs~2 and~3 determine distinct divisors of marked discriminant $20$ (Section~\ref{NL}).

\begin{corollary}\label{both}
For $21$ of the $46$ divisorial presentations both quadric fibrations admit rational sections. Each projection then gives a degree-two K3 surface varying in a unirational divisor of $\F_2$.
\end{corollary}

For cubic fourfolds containing a plane, the Main Theorem of Russo and the author \cite{DSCF} constructs sections over divisors in $\mathcal C_8$, proves unirationality on the cubic and K3 sides, and obtains polarized K3 models from secants to the union of the plane and the section. The seven divisors of degree-two K3 surfaces in that theorem are distinct from the images of our section projections, as the Picard discriminants show (Section~\ref{NL}). The two projections of a Verra fourfold also give a phenomenon visible in Corollary~\ref{both}. A surface birational to one plane can have odd degree greater than one over the other. The second quadric then has a rational point over the function field of its base as well. The same argument applies to lifts that are sections of neither projection: Proposition~\ref{oddprop} gives further presentations whose lift is a multisection of odd degree, and hence further unirational families of rational Verra fourfolds.

The search for surfaces continues the use of rational surfaces to describe special loci of cubic and Gushel--Mukai fourfolds \cite{Nuer,RS,JEMS,GM,Exp}. The construction of polarized K3 models also draws on joint work with Hoff \cite{HS}. Version~2.8.2 of the Macaulay2 package \emph{SpecialFanoFourfolds} supports these constructions for Verra fourfolds \cite{SFF,SpecialFanoFourfoldsSource}. The same plane equations that construct a surface describe its deformations. Varying the plane data produces the unirational Hilbert component. Keeping a quadric fixed computes the first-order motions of the surface in that fourfold.

The branch threefold has its own pair of conic bundles. Their discriminant sextics and the double covers parametrizing components of singular conics enter Verra's study of the Prym map \cite[\S2]{Verra}. On the double fourfold the same sextics instead give double planes. Iliev, Kapustka, Kapustka and Ranestad construct a hyper-Kähler fourfold from the conics of bidegree $(1,1)$ \cite{IKKR}. Its interpretation by moduli of twisted sheaves relates it to the degree-two K3 surfaces \cite{CKKM,KKM}. Kapustka, Kapustka and Moschetti \cite[\S4]{KKM} exhibit the family in which the preimage of the diagonal has two components (ID~7 below). Galluzzi and van Geemen \cite{GV} and Jacovskis, Meinsma and Moschetti \cite{JMM} study birational correspondences with cubics containing a plane. Sammarco \cite{Sam} constructs surfaces giving sections via a Pfaffian cubic model. Here the plane data determine the surface before the fourfold is chosen. The companion paper \cite{B22} applies similar methods to hypersurfaces of bidegree $(2,2)$ in $\PP^2\times\PP^3$.

\section{The search for surfaces}\label{search}

\subsection{Plane presentations and the lift}
Let $R=\Bl_{p_1,\ldots,p_r}\PP^2$ at general ordered points, with line class $L$ and exceptional classes $E_j$. A presentation consists of two degrees and a list of multiplicities,
\[
 A_i=d_i L-\sum_j m_{ij}E_j,\qquad H=A_1+A_2.
\]
Choose triples $u=(u_0,u_1,u_2)$ and $v=(v_0,v_1,v_2)$ in $H^0(A_1)$ and $H^0(A_2)$. If one space has dimension two, the corresponding image is a line. The nine products $u_av_b$ describe the projected surface $T\subset P$. Adjoining $s\in H^0(H)$ gives a surface $S$ in the five-dimensional cone $V\subset\PP^9$. On a resolved base-point-free presentation these are exactly the lifts over the given map, since a tenth coordinate must be a section of the same line bundle. Replacing $s$ by $\lambda s+\sum l_{ab}u_av_b$, $\lambda\ne0$, is a change of vertex coordinate on $V$. In particular, if the nine products span $H^0(H)$, every lift is projectively equivalent to $T$, embedded in a hyperplane section of $V$ missing the vertex.

Write $w$ for the vertex coordinate. Every quadric section of $V$ missing the vertex has a unique equation of the form
\begin{equation}\label{quad}
 w^2+wL_{11}(x,y)+B_{22}(x,y)=0.
\end{equation}
The subscripts are bidegrees, so there are $9+36=45$ free coefficients. The cover is smooth if and only if its branch divisor $F=L_{11}^2-4B_{22}=0$ is smooth. For fixed $u,v,s$, containment is the identity
\begin{equation}\label{contain}
s^2+s L_{11}(u,v)+B_{22}(u,v)=0
\quad\text{in }H^0(2H).
\end{equation}
This is the linear system that underlies both the search on the cone and the incidence calculation below.

\subsection{Selecting the presentations}
Set $(c,b,a)=(A_1^2,A_1 A_2,A_2^2)$. For a smooth embedded lift isomorphic to $R$,
\[
 \deg S=a+2b+c,\qquad g(S)=1+\tfrac12 H(H+K_R).
\]
The first projection is birational if $c=1$, the second if $a=1$, provided the triples have no residual base points on $R$. These conditions can be tested before constructing any implicit equations. The projection supplies a further numerical condition. For a birational map to $P$ with only ordinary double points and no contractions, the double point formula predicts
\[
2\delta=2ac+b^2-3b-6g(S)+2r.
\]
Indeed the self-intersection of $[T]$ in $P$ is $2ac+b^2$, and the second Chern number of the virtual normal bundle of $R\to P$ is $3b+6g(S)-2r$ \cite[Theorem~9.3]{Fulton}. We write $\delta$ for half this difference. It vanishes if $R\to P$ is a closed embedding. In sixteen of our types $\delta>0$. For instance, in ID~6 one has $(c,b,a)=(1,4,1)$, $g=3$ and $r=7$, giving $\delta=1$. The line through the two centres of type $(1,0)$ is contracted by the first plane map. The conic through the centre of type $(1,2)$ and the four centres of type $(0,1)$ is contracted by the second. For general centres their strict transforms meet in two points, which have the same image in $P$. In the archived example the singular locus of $T$ is zero-dimensional and its lift $S$ is smooth.

The search uses $1\le d_1\le d_2\le7$, at most seven distinct base points, multiplicities at most three in each system, and $H^2\le15$. We keep presentations with nonnegative $A_i^2$, positive $H^2$, $\delta\ge0$, and $A_i^2=1$ for at least one $i$ (this last condition is dropped in Proposition~\ref{oddprop}). Each system must have at least two expected sections. These numerical tests leave $3659$ plane presentations, ordered first by degree of the lift. For a surviving type we choose plane forms and a lift, solve \eqref{contain} and test a quadric through it for smoothness. The multidegree of $T$, and the degree and sectional genus of $S$, test the numerical predictions for the maps. The search checks $\chi(\OO_S)=1$ and $e(S)=3+r$ on the lift. Lemma~\ref{certificate} verifies the embedding of the general marked blow-up for each of the $51$ types listed in Section~\ref{catalogue}.

The search discards repeated presentations by comparing invariants of $T$ and $S$. For $T$ it uses the multidegree and bigraded Betti numbers up to exchange of the factors. For $S$ it uses the degree, genus, Euler characteristics and degrees of the ideal generators. With a time limit of five minutes per candidate, this run yielded the $51$ numbered examples of Tables~\ref{cat1} and~\ref{cat2}. Without the condition $A_i^2=1$ the same tests leave $7145$ presentations, and the corresponding run yields $90$ fourfolds: the $51$ above and $39$ whose lift is a section of neither projection.

\subsection{The marked lattice}
The three degrees $c,b,a$ are the intersections of $S$ with $h_1^2$, $h_1h_2$, $h_2^2$, respectively. 
With $H=(h_1+h_2)|_S$, the marked lattice of a smooth surface $S\subset X$ has intersection matrix
\begin{equation}\label{disc}
 M_S=\begin{pmatrix}0&0&2&c\\0&2&0&b\\2&0&0&a\\c&b&a&S^2\end{pmatrix},
 \qquad d=-\det M_S=4(2S^2-2ac-b^2),
\end{equation}
\begin{equation}\label{self}
 S^2=2a+7b+2c+2K_SH+K_S^2-e(S).
\end{equation}
Indeed, viewing $X$ in the total space of $\OO_P(1,1)$ gives $c(T_X)=(1+h_1)^3(1+h_2)^3(1+h_1+h_2)/(1+2h_1+2h_2)$. Hence $c_1(X)=2(h_1+h_2)$ and $c_2(X)=2h_1^2+7h_1h_2+2h_2^2$. The normal sequence gives \eqref{self}, and the ambient block in \eqref{disc} follows from $h_1^2h_2^2=2$. For our plane surfaces $K_S^2=9-r$ and $e(S)=3+r$.

\section{The Hilbert component and the incidence of quadrics}\label{inc}

Fix a plane presentation $\tau$. We write $\mathcal H_\tau$ for the closure in $\operatorname{Hilb}(V)$ of the family of embedded lifts and $\mathcal I_\tau$ for the incidence of smooth quadric sections through a general member of this family. Three dimensions enter the incidence, namely
\begin{equation}\label{three}
 n=h^0(N_{S/V}),\qquad q=h^0(\II_{S/V}(2)),\qquad t=h^0(N_{S/X}).
\end{equation}
The plane presentation accounts for the dimension and unirationality of $\mathcal H_\tau$. The last number measures the infinitesimal freedom left to the surface when $X$ is fixed.

\subsection{The family of surfaces}
Write $p_\bullet=(p_1,\ldots,p_r)$ for the ordered centres of the blow-up. On the open locus of independent jet conditions, the three spaces of sections of $A_1,A_2,H$ form vector bundles over an open subset of $(\PP^2)^r$. Let $\mathcal P_\tau$ be the open subset of the resulting bundle of tuples $(p_\bullet,u,v,s)$ on which the triples are base-point-free on $R$ and the lift is a closed embedding. We verify below that this open set is nonempty for each type in the catalogue. It is rational.

\begin{proposition}\label{family}
Let $K_{\mathrm{pres}}$ be the space of first-order changes of presentation that fix the embedded image. At a point of $\mathcal P_\tau$, the differential of the map sending a presentation to its image in $V$ gives an exact sequence
\[
 0\longrightarrow K_{\mathrm{pres}}\longrightarrow
 T_{(p_\bullet,u,v,s)}\mathcal P_\tau\longrightarrow
 H^0(N_{S/V})\longrightarrow 0,\qquad \dim K_{\mathrm{pres}}=10.
\]
The closure $\mathcal H_\tau$ is a unirational component of $\operatorname{Hilb}(V)$, of dimension
\begin{equation}\label{first}
 n=2r+3h^0(A_1)+3h^0(A_2)+h^0(H)-10.
\end{equation}
\end{proposition}
\begin{proof}
Consider a first-order embedded deformation $S_\epsilon\subset V$ over the dual numbers, starting from the chosen blow-down of $S$. We use the deformation theory of a blow-up at a smooth point (cf.\ \cite[Exercise~10.5]{Hart}).  Each marked exceptional curve has normal bundle $\OO_{\PP^1}(-1)$ in $S$. Its $H^1$ and $H^0$ vanish, so the curve lifts uniquely in $S_\epsilon$. The line class $L$ also lifts uniquely up to isomorphism since $H^1(\OO_S)=H^2(\OO_S)=0$. Its three sections lift since $H^1(L)=0$, and a choice of projective coordinates on the resulting linear system gives a map $S_\epsilon\to\PP^2_\epsilon$. Each lifted exceptional curve goes to a section $p_{j,\epsilon}$ of the plane. The pullback of its ideal generates $\OO(-E_{j,\epsilon})$ by Nakayama's lemma, since it does so on the special fibre. The map factors through the blow-up at the $p_{j,\epsilon}$. The resulting morphism between flat deformations is an isomorphism since it is one on the special fibre.

Projection from the vertex gives two morphisms $S_\epsilon\to\PP^2_\epsilon$. Their pullbacks of $\OO(1)$ are the unique lifts of $A_1,A_2$ and therefore have the same marked expressions in $L_\epsilon,E_{j,\epsilon}$. On identifying these line bundles, the two maps give the triples of sections. The lift coordinate is a section of their tensor product. Pushing down to the moving plane recovers the seven forms with their prescribed jets. This proves surjectivity onto the embedded tangent space.

For a fixed embedded deformation, the remaining choices are projective coordinates on the source plane (eight parameters) and the two scalar identifications of the bundles of the triples. The latter act by
\[
 (u,v,s)\longmapsto(\lambda u,\mu v,\lambda\mu s).
\]
The marked exceptional curves have no infinitesimal choices. These ten directions act freely on a presentation of an embedded surface. This gives the kernel and \eqref{first}. The same description of a fibre with a fixed marking gives dimension ten. Indeed alternative ordered blow-downs are discrete, since each exceptional curve is rigid (for these del Pezzo surfaces there are only finitely many). The image of $\mathcal P_\tau$ therefore has dimension $n$. At a general point its dimension equals the dimension of the Hilbert tangent space, so its closure is a component and the Hilbert scheme is smooth there. The choice of centres, triples and lift thus gives a rational parameter space dominating the Hilbert component.

\end{proof}

\subsection{The quadrics through a surface}
The $55$ quadrics on $\PP^9$ restrict to a $46$-dimensional space on $V$, with kernel spanned by the nine Segre quadrics. Projective normality identifies this space with $H^0(\OO_V(2))$. Thus $q=\dim (I_S/I_V)_2$. For the presentations in the tables the restriction to $H^0(R,2H)$ is surjective by Lemma~\ref{certificate}, so $q=46-h^0(R,2H)$. On the open set where $q$ is constant, the quadrics through $S$ form a projective space of dimension $q-1$. Pulling this projective bundle back to the rational space $\mathcal P_\tau$ proves that its image $\mathcal I_\tau$ is unirational. The open subset of smooth fourfolds in it has dimension $n+q-1$. For fixed $S$, the linear system has tangent space $H^0(\II_{S/X}(2))$ at $X$, since restricting their equations to $X$ quotients out the line spanned by $Q$.

\subsection{Deformations in a fixed fourfold}

Let $X=V\cap Q$ be smooth and contain $S$. All three varieties are smooth along $S$. The normal sequence is
\begin{equation}\label{normal}
 0\longrightarrow N_{S/X}\longrightarrow N_{S/V}
 \xrightarrow{\ dQ\ } \OO_S(2H)\longrightarrow0.
\end{equation}
Here the fourfold stays fixed while the surface moves. Thus $t$ is the nullity on global sections of the last arrow. One can evaluate that arrow directly on the source plane. Put
\[
 \Phi_Q(u,v,s)=s^2+sL_{11}(u,v)+B_{22}(u,v).
\]
Let $J$ be the differential of the jet conditions in all seven forms \emph{and in the centres}. Its kernel is the tangent space to $\mathcal P_\tau$. With $Q$ fixed, $D\Phi_Q$ sends $(\dot u,\dot v,\dot s,\dot p_\bullet)$ to a plane form of degree $2(d_1+d_2)$. The centre variables occur in $J$ alone, since $\Phi_Q$ is a polynomial in the coefficients of the seven forms. Since $\Phi_Q$ vanishes along the given surface, this differential on $\ker J$ represents a section of $2H$. It vanishes on the ten directions of Proposition~\ref{family}. Sequence~\eqref{normal} gives
\begin{equation}\label{third}
 t=\dim\ker\!\begin{pmatrix}J\\D\Phi_Q\end{pmatrix}-10
   =n-\operatorname{rank}\bigl(D\Phi_Q|_{\ker J}\bigr).
\end{equation}
The computation in \texttt{parameterCount} builds the two matrices in this formula. The rows of $J$ differentiate the vanishing jets, and the extra rows differentiate containment in $Q$. For a smooth embedded blow-up as in Proposition~\ref{family}, the second kernel modulo $K_{\mathrm{pres}}$ is $H^0(N_{S/X})$. This evaluates the third number in \eqref{three} using only linear algebra on plane forms.

When $R\to T\subset P$ is a closed embedding, \eqref{normal} also has an interpretation on the product itself. Complete the square and write $w'^2=F$ on the total space of $\OO_P(1,1)$. The lift is the graph of a section $w'|_T$ with zero divisor $C$, provided the section is generically nonzero. Vertical variations form $\OO_T(H)\subset N_{S/V}$, with quotient $N_{T/P}$. Their image under $dQ$ is $2w'\OO_T(H)$. Taking the quotient in \eqref{normal} gives
\[
 0\longrightarrow N_{S/X}\longrightarrow N_{T/P}
\longrightarrow \OO_C(2H)\longrightarrow0.
\]
Thus a motion of $T$ in $P$ lifts inside $X$ if and only if it satisfies the first-order condition on the contact divisor $C$. Formula~\eqref{third} continues to apply when $T$ is singular, since it is computed on $R\simeq S$.

For example, ID~6 has seven base points, $83$ variables and $42$ independent jet conditions. Its Hilbert component has dimension $83-42-10=31$. Fixing the quadric imposes another $26$ independent conditions, giving $t=5$. The space of quadrics through the lift has dimension $q=19$. The image of this incidence in the $45$-dimensional space of quadrics therefore has dimension at least $31+18-5=44$.

\subsection{The image in moduli}
For a pair $(S,X)$ as above, the fibre of the incidence over $X$ is locally a subscheme of $\operatorname{Hilb}(X)$, whose tangent space at $[S]$ has dimension $t$. Its general fibre has dimension at most this value. Consequently
\begin{equation}\label{bound}
 \operatorname{codim}\overline{\operatorname{im}(\mathcal I_\tau)}
 \ \le\ b_\tau:=45-\bigl(n+q-1-t\bigr)
\end{equation}
in the projective space of quadrics. A computation at one smooth member gives an upper bound for the general $t$. The table records the value at the specified example.

\begin{lemma}\label{certificate}
For each of the $51$ types of Tables~\ref{cat1} and~\ref{cat2}, and for each of the types of Table~\ref{oddtab}, the open family of embedded lifts and smooth fourfolds used above is nonempty. The values of $n,q$ in these tables hold on a dense open set in characteristic zero, and the displayed $t$ gives the bound \eqref{bound} there. For each projection for which the lift is a rational section, the general discriminant sextic is smooth and avoids the centres of the corresponding blow-down.
\end{lemma}
\begin{proof}
For each of these types, we use the archived member over $\mathbb F_{65521}$. At its centres the jet conditions for $A_1,A_2,H$ and $2H$ are independent. Substitution in \eqref{contain} gives the $46$ sections
\[
 u_i u_j v_k v_l\quad(i\le j,\ k\le l),\qquad s u_i v_k,\qquad s^2
\]
of $2H$. They span $H^0(R,2H)$, so $q=46-h^0(2H)$. The archived quadric section is smooth and hence misses the vertex. Its monic equation \eqref{contain} expresses $s^2$ in terms of the other $45$ sections. Those sections therefore already span $H^0(R,2H)$. For the archived quadric, adjoining $D\Phi_Q$ to the jet matrix gives $t$ by \eqref{third}.

For general centres in characteristic zero, $R$ is a del Pezzo surface. In each type $H^2>0$ and $H$ has positive intersection with the generators of the cone of curves. For $2\le r\le7$ these are the exceptional curves and the appropriate strict transforms of lines through two points, conics through five points and cubics through seven points with a double point at one of them. For $r=1$ the generators are the exceptional curve and the ruling. Hence $H$ is ample (also for $r=0$). The divisor $2H-K_R$ has square at least ten and meets every irreducible curve in degree at least three. Reider's theorem gives the very ampleness of $2H$ \cite{Reider}. Since the displayed sections span $H^0(2H)$, the ten coordinates of the lift have no common zero on $R$, and the embedding given by $|2H|$ factors through the lift followed by the quadratic Veronese map. The lift is therefore a closed embedding. Its image misses the vertex, since it lies on a smooth quadric section of $V$. Hence neither triple has a common zero on $R$. When $A_i^2=1$ the projection to the corresponding plane is birational and gives a rational section of the quadric fibration. Projection from this point on the generic fibre makes $X$ rational. When $A_i^2$ is odd, Springer's theorem gives such a rational point as well.

For each such projection, write $y^t A(x)y=0$ for the branch equation. In each type the Jacobian criterion gives a smooth sextic $\det A=0$ on the archived member. When $A_i^2=1$, the curves contracted by the projection are the exceptional curves of the blow-down, characterized by $A_i E=0$. Their images are the base points of the inverse of the projection, and $\det A$ is nonzero at each of them. Smoothness of the sextic excludes rank-one fibres of $A$. At a rank-two matrix, the differential of $\det A$ is a nonzero multiple of the differential of the branch equation in the base directions, evaluated at the kernel point, so the branch threefold and the double cover are smooth.

These calculations give the assertions for a general complex member by openness. Indeed, on the full-rank locus for the jets, the spaces of plane sections form vector bundles over the configurations of centres. Surjective substitution makes the monic incidence an affine bundle over the space of presentations. This construction is smooth over $\mathbb Z[1/2]$. Thus the open conditions on rank, smoothness and avoidance of the centres that hold at a computed point also hold on the generic fibre. In particular the tabulated tangent dimension bounds $t$ from above there.
\end{proof}

Completing the square identifies the monic chart with a nine-dimensional affine space times the vector space of branch forms. Its map to the smooth projective branch space has fibres of dimension ten, allowing overall scalar. The incidence image is invariant under these changes of vertex coordinate and under both plane projectivities. The latter have finite stabilizers on the smooth-sextic locus by Section~\ref{NL}. Hence \eqref{bound} also holds in $\V$. The lines in a chosen ruling of the generic quadric form a conic over the discriminant field. The associated Brauer class is the obstruction to identifying this conic with a projective line. A rational point of the quadric selects a line in each ruling and makes the class zero. For a very general Verra fourfold the class of either projection is nonzero \cite[\S2]{KKM}. Thus the constructible image of our incidence, whose members carry a section, has proper closure in $\V$. For the $46$ rows with $b_\tau=1$ the closure is a divisor, proving Theorem~\ref{main}(1).

\section{The two lines through a point of the section}\label{lines}

Order the factors so that $c=1$ and denote by $g:R\simeq S\to\PP^2$ the first projection. Put $B=g^*\OO(1)$ and $M=A_2$ in this ordering. The birational morphism $g$ contracts $r$ disjoint $(-1)$-curves. Indeed every curve of negative square on a del Pezzo surface has square $-1$, and the exceptional intersection matrix is negative definite. Write these curves as $E_1',\ldots,E_r'$ and write
\[
M=bB-\sum_j m_j E_j',\qquad a=M^2=b^2-\sum_j m_j^2.
\]
This is the plane marking belonging to the selected fibration. It can differ from the plane marking used to discover the surface. Since $B+M$ is ample, $m_j\ge1$.

Over the function field of the first plane, projection from the point of $S$ identifies the quadric birationally with a plane. Explicitly, in coordinates in which the point is $[1:0:0:0]$, write the equation as $t l(u)+q(u)=0$. The inverse map is
\[
[u]\longmapsto[-q(u):l(u)u].
\]
The two base points $l=q=0$ correspond to the two lines through the point on the quadric. Their field of definition is the discriminant extension. As the base point of the plane varies they give the double plane $\sigma:K\to\PP^2$ branched over the sextic $\Delta$. The polarization $D=\sigma^*\OO(1)$ has square two. We next keep track of the directions of the two lines along the exceptional curves of $g$. They give the second class on $K$.

\begin{proposition}\label{directions}
Suppose $\Delta$ is smooth and avoids the centres of $g$. There is a line bundle class $\eta$ on $K$, obtained from the directions of the lines through the section, such that
\[
\eta D=4,\qquad
\eta^2=-2a-4b+2\sum_j(m_j-2)^2.
\]
In particular $\gamma=\eta-2D$ satisfies $\gamma D=0$ and $\gamma^2=-d/2$.
\end{proposition}

\begin{proof}
Pull the quadric bundle back to $R$. We use projective bundles of lines. The bundle carrying the quadratic form is
\[
 \mathcal E=\OO_R^{\,3}\oplus\OO_R(B),\qquad q:\mathcal E\longrightarrow\OO_R(2B).
\]
Here $q$ is a quadratic form and $w$ is the last coordinate. The lifted section gives an isotropic line $N=\OO_R(-M)\subset \mathcal E$ via $(v_0,v_1,v_2,s)$. The corresponding point lies in the smooth locus of each fibre. Away from the exceptional curves this follows because the local section splits the differential of the projection, whereas the projection is singular at a vertex. Over the centres it follows from the smoothness of the fibres. Consequently the pairing with $N$ surjects onto $N^\vee(2B)$ and
\[
 G=N^\perp/N,\qquad c_1(G)=-B,\qquad
 c_2(G)=(M+2B)(M+B)-MB=a+2b+2.
\]
Here and below we identify a zero-cycle Chern number with its degree. These identities follow from the two exact sequences defining $N^\perp$ and $G$.

Put $\xi=c_1(\OO_{\PP_R(G)}(1))$. Isotropic lines in $G$ form a divisor $Z$ of class $2\xi+2B$. Such a line is an isotropic two-plane in $\mathcal E$ containing $N$, hence a line of the quadric through the marked point. Splitting off a hyperbolic plane locally using $N$ shows that the binary form has the same discriminant cover as the original quadric. The remaining form has rank two off the discriminant and rank one over it. Thus $Z=K\times_{\PP^2}R$, and $p:Z\to K$ is the blow-up of the two points over each centre. In particular $Z$ is smooth. We use $B$ also for its pullback to $Z$, where $B=p^*D$.

Set $\eta=p_*(\xi|_Z)$ in $\Pic(K)$. For the projection of $\PP_R(G)$, the pushforwards of $\xi,\xi^2,\xi^3$ are $1,-c_1(G),c_1(G)^2-c_2(G)$. Intersecting with $2\xi+2B$ gives
\[
(\xi|_Z)B=4,\qquad (\xi|_Z)^2=-2a-4b.
\]
It remains to compute the squares lost in the blow-up. The curve $E_j'$ lies in the smooth quadric over its centre. It is embedded, rational and of degree $m_j$ there. If its two projections to the rulings have degrees $e,f$, adjunction on the quadric gives $e+f=m_j$ and $(e-1)(f-1)=0$. Over the sheet corresponding to the first ruling, the tautological isotropic two-plane in the fixed four-space restricts to $\OO(-e)^{\oplus2}$ on $E_j'$ (write the quadric as the Segre surface). Its quotient by $N|_{E_j'}=\OO(-e-f)$ is the isotropic direction in $G$. The degree of $\xi$ on this exceptional curve of $p$ is therefore $e-f$, with degree $f-e$ on the other sheet. Pushing down adds $2(e-f)^2=2(m_j-2)^2$ to the square, giving the formula for $\eta$.

Finally $K_R=-3B+\sum E_j'$. Substitution in \eqref{self} gives $S^2=2a+b+2+2\sum m_j-2r$. Using $a=b^2-\sum m_j^2$ in \eqref{disc} now gives $2\eta^2-16=-d$. This proves the last assertion.
\end{proof}

All hypotheses of the proposition hold on the general incidence for the chosen projection by Lemma~\ref{certificate}. For $k\gg0$ the divisor $A_k=\gamma+kD$ is very ample since $D$ is ample. Its sections give a projective model of genus
\begin{equation}\label{genus}
g_k=1+k^2-d/4, \qquad A_kD=2k.
\end{equation}
The binary quadric of directions, its tautological line bundle and the pushforward of its divisor class all vary algebraically in the family. This proves part (2) of Theorem~\ref{main}. Small projective models, obtained by contracting curves on inverse surfaces, will be described in Section~\ref{modelssec}. Formula~\eqref{genus} gives a numerical comparison without assuming that a chosen $A_k$ is very ample for small $k$.

\section{The images in moduli}\label{NL}

For smooth discriminant the map from ordered Verra fourfolds to degree-two K3 surfaces is quasi-finite on isomorphism classes. Indeed the double plane with its given polarization recovers its plane sextic $i:\Delta\hookrightarrow\PP^2$. A symmetric quadratic matrix $A$ for the branch threefold gives a resolution
\[
 0\longrightarrow\OO_{\PP^2}(-2)^3\xrightarrow{A}\OO_{\PP^2}^3
 \longrightarrow i_*J\longrightarrow0.
\]
The cokernel is a line bundle on the smooth sextic. Duality into $\OO(-2)$ gives $J^2=\OO_\Delta(4)$, so there are finitely many choices of $J$. Its minimal symmetric presentation is unique up to congruence and scalar \cite{Beauville}, and $y^t A(x)y$ recovers the branch equation. The stabilizers are also finite. The plane sextic has finite automorphism group, and an automorphism of the presentation over the first plane acts on $J$, hence on its three global generators, by a scalar.

The image of every divisorial presentation therefore has dimension 18 and is unirational. It lies in the Noether--Lefschetz locus by Proposition~\ref{directions}. The very general K3 surface of this image has Picard rank two, since rank at least three has dimension at most 17 in $\F_2$. The full Picard discriminant then differs from $-d$ by a rational square factor. Among $d/4=4,5,\ldots,17$ there are twelve square classes. They distinguish at least twelve image divisors.

This also separates the K3 images of our chosen section projections from the seven divisors of \cite[Main Theorem]{DSCF}. The very general Picard lattice there has determinant $-e$, with $e=21,29,37,45,53,61,69$. If a divisor occurred on both lists, the lattice $\langle D,\gamma\rangle$ would have some index $j$ in that Picard lattice, giving $d=j^2e$. Since $4\mid d$ and $e$ is odd, $j$ would be even. This would give $d\ge4\cdot21=84$, whereas our largest $d$ is $68$.

\subsection*{Distinguishing the fourfold divisors}
The surface class contributes one direction beyond the three ambient classes. To tell which presentations can belong to the same divisor, we first count these directions over $\mathbb Q$ and then keep track of their integral pairings.
Let $K$ be the degree-two K3 surface of a projection with smooth discriminant and a rational section. The relation between $X$ and $K$ furnished by hyperbolic reduction is
\begin{equation}\label{mot}
[X]=[\PP^2](1+\mathbb L^2)+[K]\mathbb L
\qquad\text{in }K_0(\mathrm{Var}_{\mathbb C})
\end{equation}
where $\mathbb L=[\mathbb A^1]$. Since the discriminant is smooth, the fibres have corank at most one. A rational section therefore suffices for \eqref{mot} by \cite[Proposition~2.15 and Theorem~2.18]{KS}. See also \cite[\S2.6.2]{KS} for the application to Verra fourfolds. In degree four this gives two rational Hodge classes in addition to the classes coming from $\operatorname{Pic}(K)$. Indeed the weight-four Hodge realization of \eqref{mot}, together with semisimplicity, gives
\[
 H^4(X,\mathbb Q)\simeq \mathbb Q(-2)^2\oplus H^2(K,\mathbb Q)(-1).
\]
Since a very general $K$ on the image divisor has Picard rank two, the lattice $L_X$ of integral Hodge classes in $H^4(X,\mathbb Z)$ modulo torsion has rank four.

Consider its ambient sublattice $A=\langle h_1^2,h_1h_2,h_2^2\rangle$. To see that $A$ is primitive, take surfaces from IDs~1, 2 and~7 on complex fibres, provided by Lemma~\ref{certificate}. Their pairings with the displayed basis of $A$ are
\[
 (1,2,0),\qquad (1,1,0),\qquad (1,1,1).
\]
Transport these three surface classes to one fibre in the connected smooth family of double covers of $P$. The ambient classes stay fixed, so the pairings remain the same. Their matrix has determinant $-1$. Pairing with the transported classes therefore reads off integral coordinates on $A$ after an integral change of basis. This gives a retraction onto $A$ on every smooth fibre. The primitivity of $A$ is also proved in \cite[Proposition~1.3(a)]{GV} and, by a different argument, in \cite[Lemma~5.1]{JMM}.

Now $L_X/A\simeq\mathbb Z$. Write $[S]=kz+u$, where $z$ lifts a generator and $u\in A$. All pairings within $A$ are even, whereas $[S]$ has intersection one with a fibre of at least one projection. Thus $k$ is odd. It follows that
\[
 d=k^2|\det L_X|,\qquad
 (c,b,a)\equiv (z h_1^2, z h_1h_2,z h_2^2)\pmod 2.
\]
Two markings on the same very general ordered fourfold must therefore have the same parity triple, and their discriminants must have ratio the square of a quotient of odd integers. Among $d/4=4,\ldots,17$ the only different numbers in the same rational square class are $4,9,16$, whose $2$-adic valuations differ. Hence the fourteen values of $d$ give different divisors. At each of $d=20,32,48,52$ there are two parity triples, witnessed respectively by the pairs of IDs $(2,3)$, $(11,13)$, $(25,30)$ and $(33,35)$. This gives eighteen distinct labels among the listed divisorial presentations. The involution of $\V$ that exchanges the projections takes $(c,b,a)\bmod 2$ to $(a,b,c)\bmod 2$ and preserves $d$. For $d=16,36,64,68$, only one of these two labels occurs in the printed rows with $b_\tau=1$ and $a\not\equiv c\pmod 2$ in each case (IDs~1, 15, 46 and~49, respectively). Their images under the involution supply four further labels. This proves (3). At $d=20$ both orders already occur, with labels $(1,1,0)$ and $(0,1,1)$.

\subsection*{Sections of both projections}
In the catalogue, a surface that is a rational section of one projection has intersection number between $0$ and $8$ with a general fibre of the other. An odd-degree zero-cycle on a smooth quadric gives a rational point by Springer's theorem. Thus whenever both $c$ and $a$ are odd, both generic quadrics have a rational point. There are 22 such rows in the catalogue, including 21 with $b_\tau=1$. In seven of those 21 the same surface is a section of both projections. For each of these $21$ families the Jacobian test gives two smooth discriminant sextics on the archived member, hence also on a general member. Both K3 images have dimension $18$ by quasi-finiteness, and both are unirational. Applying the Hodge realization of \eqref{mot} for each fibration shows that their very general Picard ranks coincide, so both images are Noether--Lefschetz divisors. This proves Corollary~\ref{both}. Applying \eqref{mot} to both projections, as in \cite[\S2.6.2]{KS}, also gives $\mathbb L([K_1]-[K_2])=0$ in $K_0(\mathrm{Var}_{\mathbb C})$, so $K_1$ and $K_2$ are L-equivalent. Moreover, since both Brauer classes vanish, the equivalence of twisted derived categories in \cite[Introduction]{KKM} becomes an equivalence $D^b(K_1)\simeq D^b(K_2)$.

\subsection*{Odd multisections}
Without the condition $A_i^2=1$, the search of Section~\ref{search} also produces presentations whose lift is a section of neither projection. The numbers $c=A_1^2$ and $a=A_2^2$ are the degrees of $S$ over the bases of $\pi_1$ and $\pi_2$. If one of them is odd, the corresponding generic quadric contains a zero-cycle of odd degree, and Springer's theorem gives a rational section. Table~\ref{oddtab}, at the end of the paper, lists $\NumOddMultisections$ presentations of this kind, chosen among those produced by the search.

\begin{proposition}\label{oddprop}
Let $\tau$ be one of the presentations in Table~\ref{oddtab}, and define $\V_\tau$ as in Theorem~\ref{main}. Then $\V_\tau$ is irreducible and unirational, and its general member is rational. For the $\NumOddDivisorial$ rows with $b_\tau=1$ the locus $\V_\tau$ is a divisor.
\end{proposition}
\begin{proof}
The proof of part~(1) of Theorem~\ref{main} in Section~\ref{inc} applies without change, using Lemma~\ref{certificate}. It only uses that the members of the family carry a rational section of a quadric fibration, which is now given by Springer's theorem.
\end{proof}

For each divisorial row of Table~\ref{oddtab}, the pair formed by $d$ and the parity triple $(c,b,a)\bmod 2$ already occurs among the presentations of Theorem~\ref{main}, possibly after exchanging the projections. Thus the argument above does not distinguish these divisors from those of Theorem~\ref{main}(3), and we do not know whether they are new. Part~(2) of Theorem~\ref{main} and the Fano maps of Section~\ref{modelssec} use the section, and do not apply to these rows.

\subsection*{Other genera}
The same construction produces unirational divisors in moduli of primitively polarized K3 surfaces for infinitely many of the genera in \eqref{genus}. Indeed $D$ is primitive. In the very general rank-two Picard lattice extend it to an integral basis $(D,D')$, and write $\gamma=\alpha D+\beta D'$ with $\beta\ne0$. Then $A_k$ is primitive for every $k$ with $\gcd(k+\alpha,\beta)=1$. For large such $k$, the map from the incidence to the moduli space of pairs $(K,A_k)$ has image of dimension 18 since a fixed ample $A_k$ admits only finitely many possible $D$ with $D^2=2$ and $D A_k=2k$, by the Hodge index theorem. Conversely, for fixed $(K,D)$ there are finitely many possibilities for $\gamma$ of the given square perpendicular to $D$. This preserves dimension under either forgetful map. Unirationality follows from the marked incidence.

\section{Projective models from the inverse map}\label{modelssec}

The binary quadric of Section~\ref{lines} identifies the K3 intrinsically. Its projective realization can look quite different as the section varies. Choose a general line $\ell$ in the other plane and let $\Lambda\subset V$ be the cone over $\PP^2\times\ell$. In the three-space spanned by a general fibre $Q_z$ it cuts out a plane missing $p_z=S\cap Q_z$. Projection from $p_z$ onto that plane realizes the birational map $X\dashrightarrow\Lambda$ fibre by fibre.

To vary the target, take the least $m\ge2$ for which forms on $V$ of degree $m$ containing $S$ and having multiplicity $m-1$ on $\Lambda$ define a map $\mu:V\dashrightarrow W$ with general fibre a line meeting $S$ and $\Lambda$ once. We call $\mu$ the Fano map. On each fibre three-space these forms have the equation of the plane as a common factor of multiplicity $m-1$. The residual linear forms vanish at $p_z$. The restriction to $X$ is birational, with inverse determined by the residual intersection on a line. The package computes the image, the surface part $U$ of the inverse base locus, the exceptional curves, and a contraction to the minimal model when the computation succeeds. The two exceptional directions recover the function field of the discriminant double plane, identifying the associated surface up to birational equivalence.

\subsection*{Different inverse surfaces with the same discriminant}
For ID~2 the lifting surface is a cubic scroll. Its plane systems are lines and the pencil of lines through one point. Its triple $(c,b,a)$ is $(1,1,0)$. The quadrics giving $\mu$ map the cone to a fourfold of degree 11 in $\PP^{11}$. The inverse surface has degree 21 and sectional genus 12. It contains one exceptional line, and its contraction gives a degree-22 K3. ID~4 has the same marked discriminant 20, but starts with cubics through seven points in the second plane system. Its inverse surface has degree 15 and contains seven exceptional lines. Both calculations give the matrix $\left(\begin{smallmatrix}22&8\\8&2\end{smallmatrix}\right)$. The intermediate birational models distinguish the two constructions even where the final numerical polarizations agree.

\subsection*{The anticanonical types}
For the five types $(1,2;(0,1)^r)$, $0\le r\le4$, the lift is anticanonical on the blow-up, with $H=3L-\sum E_j=-K_R$. Equations \eqref{self} and \eqref{disc} give $S^2=12-2r$ and $d=48-8r$. All five examples have $m=2$. In order of increasing $r$ the targets $W$ have degrees $3,4,5,6,7$ in $\PP^{5+r}$. At $r=0$ the target is a cubic fourfold and the inverse is based along a genus-five K3 cut out by three quadrics. At $r=1$ the target is an intersection of two quadrics. The five computed minimal models have genera $5,7,9,11,13$, as predicted by \eqref{genus} for $k=4$. For ID~18 the archived genus-seven model has intersection matrix $\left(\begin{smallmatrix}12&8\\8&2\end{smallmatrix}\right)$.

\subsection*{Polarizations from quadrics and cubics}
For ID~16 the quadrics map $X$ birationally to $\PP^4$. The inverse surface has degree nine and sectional genus eight. Contracting its five exceptional lines gives a degree-fourteen K3 in $\PP^8$. In the archived basis its hyperplane class $A$ and curve class $C$ satisfy $A^2=14$, $AC=8$ and $C^2=2$. Cubic systems can give a different polarization at the same marked discriminant. For instance, IDs~12 and~13 both have $d=32$. For ID~12 quadrics give a K3 model of genus nine. For ID~13 cubics give one of genus eighteen.

Table~\ref{lat} gives the intersection matrices computed on explicit K3 models for all $\NumKthreeModels$ rows of the catalogue. In all of them $C^2=2$ and the determinant is $-d$. Thus, with $k=AC/2$, the class $A-kC$ is perpendicular to $C$ and has square $-d/2$, so the sectional genus and the intersection with $C$ agree with \eqref{genus}. Replacing $A$ by $A+C$ changes $(A^2,AC)$ into $(A^2+2AC+2,AC+2)$ and does not change the lattice. For instance, the matrices of ID~10 and of IDs~7, 8 and~9 are related in this way.

When the contraction $f$ cannot be computed, the package can still return a virtual lattice from the curve $C$ on $U$. It takes $A^2=2g-2$, where $g$ is the genus predicted by the degree and sectional genus of $U$ and by the exceptional curves, and computes $AC$ from the degree of $C$ on $U$ and its intersections with the exceptional curves. Such matrices have the expected determinant $-d$, but they are not certified by an explicit model. None of them is used in Table~\ref{lat}.

\begin{table}[!htbp]
\centering
\caption{Polarizations on the computed K3 models, grouped by the degree $AC$ of the curve $C$. The columns give the catalogue IDs and the square of the hyperplane class $A$. In each row $C^2=2$.}\label{lat}
\begin{tabular}{r@{\qquad}lr@{\qquad}lr@{\qquad}lr}
\toprule
&\multicolumn{2}{c}{$AC=6$}&\multicolumn{2}{c}{$AC=8$}&\multicolumn{2}{c}{$AC=10$}\\
\cmidrule(lr){2-3}\cmidrule(lr){4-5}\cmidrule(lr){6-7}
$d$ & IDs & $A^2$ & IDs & $A^2$ & IDs & $A^2$ \\\midrule
16 & --- & --- & 1 & 24 & --- & --- \\
20 & --- & --- & 2, 3, 4 & 22 & --- & --- \\
24 & --- & --- & 5, 6 & 20 & --- & --- \\
28 & 10 & 4 & 7, 8, 9 & 18 & --- & --- \\
32 & --- & --- & 11, 12 & 16 & 13, 14 & 34 \\
36 & --- & --- & 15, 16, 17 & 14 & --- & --- \\
40 & --- & --- & 18, 19 & 12 & 20, 21 & 30 \\
44 & --- & --- & 22 & 10 & 23, 24 & 28 \\
48 & --- & --- & 25 & 8 & 26, 27, 28, 29, 30, 31, 32 & 26 \\
52 & --- & --- & --- & --- & 33, 34, 35, 36 & 24 \\
56 & --- & --- & 40 & 4 & 37, 38, 39 & 22 \\
60 & --- & --- & --- & --- & 41, 42, 43, 44, 45 & 20 \\
64 & --- & --- & --- & --- & 46, 47, 48 & 18 \\
68 & --- & --- & --- & --- & 49, 50, 51 & 16 \\
\bottomrule
\end{tabular}
\end{table}

\section{Computations with Macaulay2}\label{computations}

\subsection{A divisor of discriminant forty}
For ID~18 we take the complete system of lines and a net of conics through one point. In the syntax of \texttt{surface}, \verb|[1,2]| gives their degrees and \verb|(0,1)| the two multiplicities at the centre. The following session constructs a member of this family. The outputs are shown as in \texttt{WebApp} mode, with longer responses abridged.
\begin{Mtwo}
\Minput{1}\verb|needsPackage "SpecialFanoFourfolds";|
\Minput{2}\verb|T = surface {[1,2],(0,1)};|
\Minput{3}\verb|X = verraFourfold T;|
\Minput{4}\verb|describe X|
\Moutput{4}\(\begin{aligned}[t]
&\text{Special Verra fourfold}\\
&\text{of discriminant }40=-\det\begin{pmatrix}0&0&2&1\\0&2&0&2\\2&0&0&3\\1&2&3&10\end{pmatrix}\\
&\text{containing a rational surface of degree }8\text{ and sectional genus }1\\
&\text{cut out by }21\text{ hypersurfaces of degrees }1^1\;2^{20}\\
&\text{whose projection to }\PP^2\times\PP^2\text{ has plane representation }(1,2;\,(0,1))\\
&\star\ \text{The surface is a rational section of the first quadric fibration}\\
&\phantom{\star\ }\text{and meets the generic fiber of the second one in 3 points}
\end{aligned}\)
\end{Mtwo}
The lift $S$ is the anticanonical image of the blow-up of the plane at the centre. The last column of the matrix gives the fibre degrees $1$ and $3$. Thus the second fibration also has a rational section by Springer's theorem.
\begin{Mtwo}
\Minput{5}\verb|parameterCount(X,Verbose=>true)|
\begin{Verbatim}[fontsize=\scriptsize]
-- dimension of the family of surfaces in Y with the same plane
   representation: 25
-- h^0(I_{S,Y}(2)) = 21 = h^0(O_Y(2)) - h^0(O_S(2)),
   that is, h^1(I_{S,Y}(2)) = 0;
-- dimension of the family + 20 = 45
-- dimension of the tangent space to the subfamily of surfaces
   contained in X: 1
\end{Verbatim}
\Moutput{5}\(\left(1,\left(21,25,1\right)\right)\)
\end{Mtwo}
Here \texttt{Y} denotes the cone $V$. The incidence has dimension $25+20=45$, and the fibre over $X$ has tangent dimension one. Its image in the $\PP^{45}$ of quadrics therefore has dimension at least $44$. Theorem~\ref{main} identifies its image in moduli as a divisor.

\subsection{The K3 surface and its projective models}
For the same fourfold we can follow the inverse map all the way to the K3 surface. The first call to \texttt{polarizedK3surface} finds $U$ in the base locus of the inverse and contracts its exceptional line.
\begin{Mtwo}
\Minput{6}\verb|E = polarizedK3surface(X,Verbose=>true)|
\begin{Verbatim}[fontsize=\scriptsize]
-- inverse map computed: defined by forms of degree 3
-- result: surface in PP^6 cut out by 5 hypersurfaces of degree 2
-- computing the map f from U to the minimal K3 surface in PP^7
\end{Verbatim}
\Moutput{6}\(\begin{aligned}[t]
&\text{K3 surface associated to }X\\
&\text{Mirror fourfold: complete intersection in }\PP^6\text{ of type }2^2\\
&\text{Surface }U\text{: surface of degree }11\text{ and sectional genus }7\\
&\quad\text{cut out by }5\text{ hypersurfaces of degree }2,\quad\chi(\mathcal O_U)=2\\
&\text{Exceptional curves: 1 line}\\
&\text{Minimal K3 surface }\widetilde U\text{: surface in }\PP^7\text{ of degree }12\text{ and sectional genus }7\\
&\quad\text{cut out by }10\text{ hypersurfaces of degree }2
\end{aligned}\)
\end{Mtwo}
The four objects $\mu,U$, the exceptional curves and the contraction $f$ can be recovered with \texttt{building E}. The second call starts with the inverse image on $S$ of a general line $\ell'$ in the base of the first fibration. On the minimal K3 model the resulting curve $C$ parametrizes the two line directions over points of $\ell'$. Thus $[C]=\sigma^*[\ell']=D$ in the notation of Section~\ref{lines}. Its degree in the genus-seven model is $AC=8$, where $A$ is the hyperplane class.
\begin{Mtwo}
\Minput{7}\verb|E = polarizedK3surface(E,Verbose=>true)|
\begin{Verbatim}[fontsize=\scriptsize]
-- obtained a curve on U of degree 8 and genus 2
-- computing image on K3 surface...
-- constructing lattice-polarized K3 with (g, d, C^2) = (7, 8, 2)
\end{Verbatim}
\Moutput{7}\(\begin{aligned}[t]
&\text{K3 surface associated to }X\\[-2pt]
&\quad\vdots\\[-2pt]
&\text{Lattice intersection matrix on }\widetilde U\text{: }
  \begin{pmatrix}12&8\\8&2\end{pmatrix}\quad(\det=-40)\ \checkmark
\end{aligned}\)
\end{Mtwo}
The lattice gives other polarizations on the same K3 surface. For instance, $(A+C)^2=30$. The class $A+C$ gives the following projective model.
\begin{Mtwo}
\Minput{8}\verb|latticePolarization E|
\Moutput{8}
\begin{Verbatim}[fontsize=\scriptsize]
Lattice rank-2 polarization with intersection matrix: | 12 8 |
                                                      | 8  2 |
(a,b) = (0,1)  -> g = 2   H.C = 8  det = 2*12-8^2   = -40  (*)
(a,b) = (1,0)  -> g = 7   H.C = 8  det = 12*2-8^2   = -40  (*)
(a,b) = (2,-1) -> g = 10  H.C = 14 det = 18*2-14^2  = -160
(a,b) = (3,-2) -> g = 11  H.C = 20 det = 20*2-20^2  = -360
(a,b) = (1,1)  -> g = 16  H.C = 10 det = 30*2-10^2  = -40  (*)
 ...
\end{Verbatim}
\smallskip
\Minput{9}\verb|E(1,1)|
\Moutput{9}\(\begin{aligned}[t]
&\text{Lattice-polarized K3 surface of genus }16\text{ in }\PP^{16}\\
&\text{of lattice discriminant }\det\begin{pmatrix}30&10\\10&2\end{pmatrix}=-40
\end{aligned}\)
\end{Mtwo}

\subsection{The catalogue and the software}
The search of Section~\ref{search} uses
\begin{verbatim}
discoverVerraFourfolds(7,7,"MaxDegree"=>15,"RationalSectionOnly"=>true)
\end{verbatim}
With the option \texttt{RationalSectionOnly} set to \texttt{false}, the same command also produces lifts that are not sections, and the presentations of Table~\ref{oddtab} are chosen among them. When $U$ is not normal, \texttt{polarizedK3surface} first tries to compute the contraction without normalizing $U$, using quotients of forms on $U$ whose denominators vanish on the exceptional curves and on the non-normal locus. The result is accepted only when there are exactly $g+1$ independent sections and the quadrics through the image cut out a surface with the Hilbert polynomial of a K3 surface of the predicted genus $g$. The virtual lattices of Section~\ref{modelssec} are obtained with the virtual strategies of \texttt{polarizedK3surface}, such as
\begin{verbatim}
polarizedK3surface polarizedK3surface(X,Strategy=>"Genus2Curve-Virtual")
\end{verbatim}
The command \texttt{example(i,4)} retrieves the $i$th of the $51$ entries of Tables~\ref{cat1} and~\ref{cat2}, and \verb|example "v_1"|, for instance, the first row of Table~\ref{oddtab}. To construct a new member of the family with ID~18, for example, use \verb|specialFourfold "Verra-18"|. More generally, the constructor \texttt{verraFourfold}, which can also be called as \texttt{specialFourfold}, accepts a surface in $\B$, as in the session above, or a surface contained in a fivefold of $\PP^9$ projectively equivalent to $V$. In the first case it replaces the surface by its lift to $V$. In the second case the package computes a projective equivalence with the standard cone, from which it obtains the two quadric fibrations. The fourfold is then cut out by a general quadric containing the surface.

The computations use Macaulay2~1.26.11, \emph{SpecialFanoFourfolds} version~2.8.2 and \emph{MultiprojectiveVarieties} version~2.7.3 \cite{M2,SFF,SpecialFanoFourfoldsSource}.\footnote{Before Macaulay2~1.27.01, the current versions of the packages can be installed with the file \texttt{downloadSFF.m2} in \cite{SFFExamples}.} The command \verb|store "@"| loads the published examples into the local archive, replacing its previous contents.

\section{Catalogue}\label{catalogue}

The tables give the marked presentations in order of increasing discriminant, with the official IDs of \emph{SpecialFanoFourfolds}. A multiplicity pair $(i,j)^k$ denotes $k$ distinct centres of multiplicities $i,j$ in the two plane systems. The triple $(c,b,a)$ gives the three intersection numbers of the systems, $\deg S$ and $g(S)$ are the degree and sectional genus of $S$, and $\delta$ is the double-point invariant of the projection. For each archived pair $(S,X)$, the columns $n,q,t$ record in order
\[
 h^0(N_{S/V}),\qquad h^0(\II_{S/V}(2)),\qquad h^0(N_{S/X}).
\]
They give the upper bound $b_\tau=46-n-q+t$. The last column is the degree $m$ of the forms defining the birational construction in Section~\ref{modelssec}. Of the $51$ Fano maps, $18$ are given by quadrics and $33$ by cubics. Table~\ref{lat} records the polarizations computed by the inverse-map construction.

Tables~\ref{inversecatalogue} and~\ref{inversecatalogue2} give the invariants of $W$ and $U$ for the rows of Tables~\ref{cat1} and~\ref{cat2}, respectively, together with the degrees of the generators of the ideals of $S$, $W$ and $U$ and the genus of the computed K3 model. All tables are extracted from the output of \texttt{texTables}. The complete output, which also contains the individual intersection matrices, can be reproduced from the archive of examples \cite{SFFExamples}.

\begin{table}[!htbp]\centering
\caption{Marked surfaces and their fourfolds, $16\le d\le48$.}\label{cat1}
\normalsize\setlength{\tabcolsep}{2.5pt}\renewcommand{\arraystretch}{1.12}
\begin{tabular*}{\linewidth}{@{\extracolsep{\fill}}rrlrcrrrrrrr@{}}
\toprule ID&$d_1,d_2$&Multiplicity pairs&$c,b,a$&$\deg S,g(S)$&$d$&$\delta$&$n$&$q$&$t$&$b_\tau$&$m$\\\midrule
1&1,2&$(0,1)^{4}$&1,2,0&5,1&16&0&19&30&4&1&2\\
\addlinespace[1.4pt]
2&1,1&$(0,1)$&1,1,0&3,0&20&0&12&34&1&1&2\\
3&1,3&$(1,0),(0,2),(0,1)^{4}$&0,3,1&7,2&20&0&24&26&5&1&2\\
4&1,3&$(0,1)^{7}$&1,3,2&9,3&20&0&30&22&7&1&2\\
\addlinespace[1.4pt]
5&1,2&$(0,1)^{3}$&1,2,1&6,1&24&0&21&27&3&1&2\\
6&2,3&$(1,2),(1,0)^{2},(0,1)^{4}$&1,4,1&10,3&24&1&31&19&5&1&2\\
\addlinespace[1.4pt]
7&1,1&$\varnothing$&1,1,1&4,0&28&0&14&31&0&1&2\\
8&1,3&$(0,2),(0,1)^{4}$&1,3,1&8,2&28&0&26&23&4&1&2\\
9&1,3&$(0,1)^{6}$&1,3,3&10,3&28&0&32&19&6&1&2\\
10&2,4&$(1,3),(0,1)^{6}$&3,5,1&14,4&28&3&40&9&4&1&3\\
\addlinespace[1.4pt]
11&1,2&$(0,2)$&1,2,0&5,0&32&0&17&28&0&1&2\\
12&1,2&$(0,1)^{2}$&1,2,2&7,1&32&0&23&24&2&1&2\\
13&2,3&$(1,2),(1,0),(0,1)^{4}$&2,4,1&11,3&32&1&33&16&4&1&3\\
14&1,4&$(1,0),(0,2)^{3},(0,1)^{3}$&0,4,1&9,3&32&0&27&22&7&4&3\\
\addlinespace[1.4pt]
15&1,3&$(0,2),(0,1)^{3}$&1,3,2&9,2&36&0&28&20&3&1&2\\
16&1,3&$(0,1)^{5}$&1,3,4&11,3&36&0&34&16&5&1&2\\
17&2,4&$(1,3),(1,0)^{2},(0,1)^{3}$&1,5,4&15,4&36&3&42&6&3&1&3\\
\addlinespace[1.4pt]
18&1,2&$(0,1)$&1,2,3&8,1&40&0&25&21&1&1&2\\
19&1,4&$(0,2)^{3},(0,1)^{3}$&1,4,1&10,3&40&0&29&19&3&1&2\\
20&2,3&$(1,2),(0,1)^{4}$&3,4,1&12,3&40&1&35&13&3&1&3\\
21&1,4&$(0,2)^{2},(0,1)^{5}$&1,4,3&12,4&40&0&35&15&5&1&3\\
\addlinespace[1.4pt]
22&1,3&$(0,2),(0,1)^{2}$&1,3,3&10,2&44&0&30&17&2&1&2\\
23&1,3&$(0,1)^{4}$&1,3,5&12,3&44&0&36&13&4&1&3\\
24&2,3&$(1,1),(1,0)^{2},(0,2),(0,1)^{3}$&1,5,1&12,4&44&1&32&15&2&1&3\\
\addlinespace[1.4pt]
25&1,2&$\varnothing$&1,2,4&9,1&48&0&27&18&0&1&2\\
\bottomrule
\end{tabular*}
\end{table}

\begin{table}[!htbp]\centering
\caption{Marked surfaces and their fourfolds, $48\le d\le68$ (continued).}\label{cat2}
\normalsize\setlength{\tabcolsep}{2.5pt}\renewcommand{\arraystretch}{1.12}
\begin{tabular*}{\linewidth}{@{\extracolsep{\fill}}rrlrcrrrrrrr@{}}
\toprule ID&$d_1,d_2$&Multiplicity pairs&$c,b,a$&$\deg S,g(S)$&$d$&$\delta$&$n$&$q$&$t$&$b_\tau$&$m$\\\midrule
26&1,4&$(0,2)^{3},(0,1)^{2}$&1,4,2&11,3&48&0&31&16&2&1&3\\
27&2,3&$(1,2),(1,0)^{2},(0,1)$&1,4,4&13,3&48&1&37&10&2&1&3\\
28&1,4&$(0,2)^{2},(0,1)^{4}$&1,4,4&13,4&48&0&37&12&4&1&3\\
29&1,4&$(0,2),(0,1)^{6}$&1,4,6&15,5&48&0&43&8&6&1&3\\
30&2,3&$(1,0)^{2},(0,2),(0,1)^{4}$&2,6,1&15,5&48&3&37&8&0&1&3\\
31&2,3&$(1,0)^{3},(0,2),(0,1)^{3}$&1,6,2&15,5&48&3&37&8&0&1&3\\
32&1,4&$(0,2)^{4}$&1,4,0&9,2&48&0&25&20&2&3&2\\
\addlinespace[1.4pt]
33&1,3&$(0,2),(0,1)$&1,3,4&11,2&52&0&32&14&1&1&3\\
34&1,3&$(0,1)^{3}$&1,3,6&13,3&52&0&38&10&3&1&3\\
35&2,3&$(1,1),(1,0),(0,2),(0,1)^{3}$&2,5,1&13,4&52&1&34&12&1&1&3\\
36&2,3&$(1,1),(1,0)^{2},(0,1)^{4}$&1,5,4&15,5&52&1&40&8&3&1&3\\
\addlinespace[1.4pt]
37&1,4&$(0,2)^{3},(0,1)$&1,4,3&12,3&56&0&33&13&1&1&3\\
38&2,3&$(1,2),(1,0)^{2}$&1,4,5&14,3&56&1&39&7&1&1&3\\
39&1,4&$(0,2)^{2},(0,1)^{3}$&1,4,5&14,4&56&0&39&9&3&1&3\\
40&2,4&$(1,1)^{2},(1,0),(0,2)^{3},(0,1)$&1,6,1&14,5&56&2&33&11&0&2&3\\
\addlinespace[1.4pt]
41&1,3&$(0,2)$&1,3,5&12,2&60&0&34&11&0&1&3\\
42&1,5&$(0,2)^{6}$&1,5,1&12,4&60&0&30&15&0&1&3\\
43&1,3&$(0,1)^{2}$&1,3,7&14,3&60&0&40&7&2&1&3\\
44&2,3&$(1,1),(0,2),(0,1)^{3}$&3,5,1&14,4&60&1&36&9&0&1&3\\
45&1,5&$(0,2)^{5},(0,1)^{2}$&1,5,3&14,5&60&0&36&11&2&1&3\\
\addlinespace[1.4pt]
46&1,4&$(0,2)^{3}$&1,4,4&13,3&64&0&35&10&0&1&3\\
47&1,4&$(0,2)^{2},(0,1)^{2}$&1,4,6&15,4&64&0&41&6&2&1&3\\
48&2,4&$(1,1)^{2},(0,2)^{3},(0,1)$&2,6,1&15,5&64&2&35&8&0&3&3\\
\addlinespace[1.4pt]
49&1,3&$(0,1)$&1,3,8&15,3&68&0&42&4&1&1&3\\
50&1,5&$(0,2)^{5},(0,1)$&1,5,4&15,5&68&0&38&8&1&1&3\\
51&2,3&$(1,1),(1,0)^{2},(0,2)$&1,5,4&15,4&68&1&38&6&0&2&3\\
\bottomrule
\end{tabular*}
\end{table}
\clearpage
\begin{table}[!htbp]\centering
\caption{The inverse-map construction, $16\le d\le48$. For $W\subset\PP^N$ we list $(N,\deg W,g(W))$, where $g(W)$ is the sectional genus, and for $U$ we list $(\deg U,g(U),\chi(\OO_U))$. The columns $I_S$, $I_W$, $I_U$ give the degrees of minimal generators of the ideals of $S\subset\PP^9$, $W\subset\PP^N$ and $U\subset\PP^N$, with exponents denoting multiplicities ($\varnothing$ when $W=\PP^4$). The pair $(l,e)$ describes the exceptional curves on $U$ computed by the package: $l$ lines and further curves of total degree $e$. The final column is the genus of the K3 model in Table~\ref{lat}. The rows are those of Table~\ref{cat1}.}\label{inversecatalogue}
{\small\setlength{\tabcolsep}{4pt}\renewcommand{\arraystretch}{1.13}
\begin{tabular}{@{}r@{\hskip 10pt}l@{\hskip 12pt}cl@{\hskip 12pt}cl@{\hskip 12pt}cr@{}}
\toprule ID&$I_S$&$W$&$I_W$&$U$&$I_U$&$l,e$&$g_{K3}$\\\midrule
1 & $1^{4}\,2^{5}$ & $9,7,1$ & $2^{14}$ & $20,13,2$ & $2^{17}$ & $4,0$ & 13 \\
\addlinespace[3pt]
2 & $1^{5}\,2^{3}$ & $11,11,3$ & $2^{25}$ & $21,12,2$ & $2^{35}$ & $1,0$ & 12 \\
3 & $1^{3}\,2^{8}$ & $7,4,0$ & $2^{6}$ & $17,12,1$ & $2^{6}\,3^{10}$ & $5,0$ & 12 \\
4 & $1^{2}\,2^{12}$ & $6,3,0$ & $2^{3}$ & $15,12,2$ & $2^{3}\,3^{6}$ & $7,0$ & 12 \\
\addlinespace[3pt]
5 & $1^{3}\,2^{9}$ & $8,6,1$ & $2^{9}$ & $17,11,2$ & $2^{12}$ & $3,0$ & 11 \\
6 & $1^{1}\,2^{18}$ & $4,1,0$ & $\varnothing$ & $10,11,5$ & $4^{5}$ & $6,2$ & 11 \\
\addlinespace[3pt]
7 & $1^{4}\,2^{6}$ & $10,10,3$ & $2^{18}$ & $18,10,2$ & $2^{28}$ & $0,0$ & 10 \\
8 & $1^{2}\,2^{13}$ & $6,3,0$ & $2^{3}$ & $14,10,1$ & $2^{3}\,3^{7}$ & $4,0$ & 10 \\
9 & $1^{1}\,2^{18}$ & $5,2,0$ & $2^{1}$ & $12,10,2$ & $2^{1}\,3^{3}\,4^{1}$ & $6,0$ & 10 \\
10 & $2^{18}\,3^{6}$ & $7,5,1$ & $2^{5}$ & $21,18,2$ & $2^{5}\,3^{8}$ & $7,0$ & 3 \\
\addlinespace[3pt]
11 & $1^{3}\,2^{10}$ & $8,6,1$ & $2^{9}$ & $16,9,1$ & $2^{12}\,3^{1}$ & $0,0$ & 9 \\
12 & $1^{2}\,2^{14}$ & $7,5,1$ & $2^{5}$ & $14,9,2$ & $2^{8}$ & $2,0$ & 9 \\
13 & $2^{25}$ & $10,10,3$ & $2^{18}$ & $25,17,2$ & $2^{21}\,3^{3}$ & $5,2$ & 18 \\
14 & $1^{3}\,2^{4}\,3^{9}$ & $12,12,3$ & $2^{33}$ & $30,18,-1$ & $2^{36}\,3^{3}$ & $4,0$ & 18 \\
\addlinespace[3pt]
15 & $1^{1}\,2^{19}$ & $5,2,0$ & $2^{1}$ & $11,8,1$ & $2^{1}\,3^{4}$ & $3,0$ & 8 \\
16 & $2^{25}$ & $4,1,0$ & $\varnothing$ & $9,8,2$ & $4^{6}$ & $5,0$ & 8 \\
17 & $2^{15}\,3^{13}$ & $6,4,1$ & $2^{2}$ & $18,16,2$ & $2^{2}\,3^{5}\,4^{1}$ & $6,0$ & 8 \\
\addlinespace[3pt]
18 & $1^{1}\,2^{20}$ & $6,4,1$ & $2^{2}$ & $11,7,2$ & $2^{5}$ & $1,0$ & 7 \\
19 & $1^{1}\,2^{18}$ & $4,1,0$ & $\varnothing$ & $9,7,-1$ & $4^{5}$ & $4,0$ & 7 \\
20 & $2^{22}\,3^{1}$ & $9,9,3$ & $2^{12}$ & $22,15,2$ & $2^{15}\,3^{3}$ & $4,2$ & 16 \\
21 & $2^{24}$ & $10,10,3$ & $2^{18}$ & $25,16,0$ & $2^{21}\,3^{2}$ & $5,0$ & 16 \\
\addlinespace[3pt]
22 & $2^{26}$ & $4,1,0$ & $\varnothing$ & $8,6,1$ & $3^{1}\,4^{4}$ & $2,0$ & 6 \\
23 & $2^{22}$ & $11,14,6$ & $2^{22}$ & $24,15,2$ & $2^{32}$ & $4,0$ & 15 \\
24 & $2^{24}$ & $8,6,1$ & $2^{9}$ & $21,14,-1$ & $2^{9}\,3^{14}$ & $3,2$ & 15 \\
\addlinespace[3pt]
25 & $2^{27}$ & $5,3,1$ & $3^{1}$ & $8,5,2$ & $2^{3}$ & $0,0$ & 5 \\
\bottomrule
\end{tabular}}
\end{table}
\begin{table}[!htbp]\centering
\caption{The inverse-map construction, $48\le d\le68$ (continued).}\label{inversecatalogue2}
{\small\setlength{\tabcolsep}{4pt}\renewcommand{\arraystretch}{1.13}
\begin{tabular}{@{}r@{\hskip 10pt}l@{\hskip 12pt}cl@{\hskip 12pt}cl@{\hskip 12pt}cr@{}}
\toprule ID&$I_S$&$W$&$I_W$&$U$&$I_U$&$l,e$&$g_{K3}$\\\midrule
26 & $2^{25}$ & $10,10,3$ & $2^{18}$ & $24,14,-1$ & $2^{21}\,3^{3}$ & $2,0$ & 14 \\
27 & $2^{19}\,3^{3}$ & $8,8,3$ & $2^{7}$ & $19,13,2$ & $2^{10}\,3^{3}$ & $3,2$ & 14 \\
28 & $2^{21}\,3^{1}$ & $9,9,3$ & $2^{12}$ & $22,14,0$ & $2^{15}\,3^{2}$ & $4,0$ & 14 \\
29 & $2^{17}\,3^{5}$ & $8,8,3$ & $2^{7}$ & $20,14,1$ & $2^{10}\,3^{1}$ & $6,0$ & 14 \\
30 & $2^{17}\,3^{5}$ & $5,2,0$ & $2^{1}$ & $15,13,-4$ & $2^{1}\,4^{7}\,5^{1}$ & $2,1$ & 14 \\
31 & $2^{17}$ & $4,1,0$ & $\varnothing$ & $11,11,1$ & $5^{10}\,6^{1}$ & $3,6$ & 14 \\
32 & $1^{1}\,2^{19}$ & $4,1,0$ & $\varnothing$ & $8,5,-2$ & $3^{1}\,4^{3}$ & $0,0$ & 14 \\
\addlinespace[3pt]
33 & $2^{23}$ & $11,14,6$ & $2^{22}$ & $23,13,1$ & $2^{32}$ & $1,0$ & 13 \\
34 & $2^{19}\,3^{2}$ & $10,13,6$ & $2^{15}$ & $21,13,2$ & $2^{25}$ & $3,0$ & 13 \\
35 & $2^{21}$ & $7,5,1$ & $2^{5}$ & $18,12,-1$ & $2^{5}\,3^{11}$ & $2,2$ & 13 \\
36 & $2^{17}\,3^{4}$ & $6,4,1$ & $2^{2}$ & $16,12,0$ & $2^{2}\,3^{7}$ & $4,2$ & 13 \\
\addlinespace[3pt]
37 & $2^{22}\,3^{1}$ & $9,9,3$ & $2^{12}$ & $21,12,-1$ & $2^{15}\,3^{3}$ & $1,0$ & 12 \\
38 & $2^{16}\,3^{8}$ & $7,7,3$ & $2^{3}\,3^{1}$ & $16,11,2$ & $2^{6}\,3^{4}$ & $2,2$ & 12 \\
39 & $2^{18}\,3^{3}$ & $8,8,3$ & $2^{7}$ & $19,12,0$ & $2^{10}\,3^{2}$ & $3,0$ & 12 \\
40 & $2^{20}$ & $5,2,0$ & $2^{1}$ & $13,10,-2$ & $2^{1}\,3^{1}\,4^{7}$ & $1,4$ & 3 \\
\addlinespace[3pt]
41 & $2^{20}\,3^{2}$ & $10,13,6$ & $2^{15}$ & $20,11,1$ & $2^{25}$ & $0,0$ & 11 \\
42 & $2^{24}$ & $8,6,1$ & $2^{9}$ & $20,11,-4$ & $2^{9}\,3^{14}$ & $0,0$ & 11 \\
43 & $2^{16}\,3^{15}$ & $9,12,6$ & $2^{9}\,3^{1}$ & $18,11,2$ & $2^{19}$ & $2,0$ & 11 \\
44 & $2^{18}\,3^{2}$ & $6,4,1$ & $2^{2}$ & $15,10,-1$ & $2^{2}\,3^{8}$ & $1,2$ & 11 \\
45 & $2^{20}$ & $7,5,1$ & $2^{5}$ & $18,11,-3$ & $2^{5}\,3^{10}$ & $2,0$ & 11 \\
\addlinespace[3pt]
46 & $2^{19}\,3^{3}$ & $8,8,3$ & $2^{7}$ & $18,10,-1$ & $2^{10}\,3^{3}$ & $0,0$ & 10 \\
47 & $2^{15}\,3^{13}$ & $7,7,3$ & $2^{3}\,3^{1}$ & $16,10,0$ & $2^{6}\,3^{3}$ & $2,0$ & 10 \\
48 & $2^{17}$ & $4,1,0$ & $\varnothing$ & $10,8,-2$ & $4^{1}\,5^{8}\,6^{1}$ & $0,4$ & 10 \\
\addlinespace[3pt]
49 & $2^{13}\,3^{30}$ & $8,11,6$ & $2^{4}\,3^{4}$ & $15,9,2$ & $2^{14}$ & $1,0$ & 9 \\
50 & $2^{17}\,3^{4}$ & $6,4,1$ & $2^{2}$ & $15,9,-3$ & $2^{2}\,3^{7}\,4^{1}$ & $1,0$ & 9 \\
51 & $2^{15}\,3^{6}$ & $5,3,1$ & $3^{1}$ & $12,8,-1$ & $3^{6}$ & $0,2$ & 9 \\
\bottomrule
\end{tabular}}
\end{table}

\begin{table}[!htbp]\centering
\caption{Presentations whose lift is a multisection of odd degree of at least one projection. The columns are as in Tables~\ref{cat1} and~\ref{cat2}; since the lift is not a section, there is no Fano map.}\label{oddtab}
\normalsize\setlength{\tabcolsep}{2.5pt}\renewcommand{\arraystretch}{1.12}
\begin{tabular*}{\linewidth}{@{\extracolsep{\fill}}lrlrcrrrrrr@{}}
\toprule ID&$d_1,d_2$&Multiplicity pairs&$c,b,a$&$\deg S,g(S)$&$d$&$\delta$&$n$&$q$&$t$&$b_\tau$\\\midrule
v\_1&2,3&$(1,2),(0,1)$&3,4,4&15,3&16&7&41&4&0&1\\
\addlinespace[1.4pt]
v\_2&1,2&$(1,1)$&0,1,3&5,0&20&0&20&28&3&1\\
v\_3&1,3&$(1,2)$&0,1,5&7,0&20&0&28&22&5&1\\
v\_4&3,3&$(1,1)^{6},(0,1)$&3,3,2&11,4&20&1&34&18&7&1\\
v\_5&2,4&$(1,3),(0,1)^{5}$&3,5,2&15,4&20&5&42&6&3&1\\
\addlinespace[1.4pt]
v\_6&2,3&$(1,2),(0,1)^{2}$&3,4,3&14,3&24&5&39&7&1&1\\
v\_7&3,3&$(1,1)^{5},(1,0),(0,1)$&3,4,3&14,5&24&3&39&11&5&1\\
\addlinespace[1.4pt]
v\_8&2,2&$(1,1)$&3,3,3&12,2&28&4&34&11&0&1\\
\addlinespace[1.4pt]
v\_9&2,2&$(1,2)$&3,2,0&7,0&32&0&25&22&2&1\\
v\_10&2,3&$(2,2)$&0,2,5&9,0&32&0&33&16&4&1\\
v\_11&2,4&$(2,3)$&0,2,7&11,0&32&0&41&10&6&1\\
v\_12&2,3&$(1,2),(0,1)^{3}$&3,4,2&13,3&32&3&37&10&2&1\\
v\_13&2,3&$(1,1)^{2},(0,1)^{4}$&2,4,3&13,4&32&2&37&12&4&1\\
v\_14&2,3&$(1,2),(1,0)$&2,4,5&15,3&32&5&41&4&0&1\\
v\_15&2,3&$(1,1)^{2},(0,1)^{2}$&2,4,5&15,4&32&4&41&6&2&1\\
v\_16&2,2&$(0,1)$&4,4,3&15,3&32&6&39&4&0&3\\
\addlinespace[1.4pt]
v\_17&2,3&$(1,3)$&3,3,0&9,0&36&1&30&16&1&1\\
v\_18&3,3&$(2,3)$&5,3,0&11,0&36&1&38&10&3&1\\
v\_19&2,2&$(1,1),(0,1)$&3,3,2&11,2&36&2&32&14&1&1\\
v\_20&3,4&$(3,3)$&0,3,7&13,0&36&1&46&4&5&1\\
v\_21&2,3&$(1,1),(0,1)^{6}$&3,5,2&15,5&36&3&40&8&3&1\\
v\_22&2,3&$(1,1),(1,0),(0,1)^{5}$&2,5,3&15,5&36&3&40&8&3&1\\
\addlinespace[1.4pt]
v\_23&2,2&$(1,0),(0,1)$&3,4,3&14,3&40&4&37&7&0&2\\
\addlinespace[1.4pt]
v\_24&2,2&$(1,0),(0,1)^{2}$&3,4,2&13,3&48&2&35&10&0&1\\
\addlinespace[1.4pt]
v\_25&2,3&$(1,1),(0,2),(0,1)^{2}$&3,5,2&15,4&52&3&38&6&0&2\\
\bottomrule
\end{tabular*}
\end{table}
\FloatBarrier

\section*{Acknowledgements}
The author thanks Claude, the AI assistant developed by Anthropic, for its assistance during this work, both on the mathematical side and in the development and testing of the code.


\begin{thebibliography}{CKKM19}

\bibitem[Bea00]{Beauville}
A.~Beauville, \emph{Determinantal hypersurfaces}, Michigan Math. J. \textbf{48}
  (2000), 39--64.

\bibitem[CKKM19]{CKKM}
C.~Camere, G.~Kapustka, M.~Kapustka, and G.~Mongardi, \emph{Verra fourfolds,
  twisted sheaves and the last involution}, Int. Math. Res. Not. IMRN
  \textbf{2019} (2019), 6661--6710.

\bibitem[Ful98]{Fulton}
W.~Fulton, \emph{Intersection theory}, second ed., Ergeb. Math. Grenzgeb. (3),
  no.~2, Springer-Verlag, Berlin, 1998.

\bibitem[GS26]{M2}
D.~R. Grayson and M.~E. Stillman, \emph{{\sc Macaulay2} --- {A} software system
  for research in algebraic geometry (version 1.26.11)}, Home page:
  \url{https://macaulay2.com/}, 2026.

\bibitem[GvG26]{GV}
F.~Galluzzi and B.~van Geemen, \emph{Some families of birational cubic and
  {V}erra fourfolds}, Preprint, \url{https://arxiv.org/abs/2611.15908}, 2026.

\bibitem[Har10]{Hart}
R.~Hartshorne, \emph{Deformation theory}, Graduate Texts in Mathematics, vol.
  257, Springer, New York, 2010.

\bibitem[HS22]{HS}
M.~Hoff and G.~Staglian\`o, \emph{Explicit constructions of {K}3 surfaces and
  unirational {N}oether--{L}efschetz divisors}, J. Algebra \textbf{611} (2022),
  630--650.

\bibitem[IKKR17]{IKKR}
A.~Iliev, G.~Kapustka, M.~Kapustka, and K.~Ranestad, \emph{Hyperk{\"a}hler
  fourfolds and {K}ummer surfaces}, Proc. Lond. Math. Soc. (3) \textbf{115}
  (2017), 1276--1316.

\bibitem[JMM26]{JMM}
A.~Jacovskis, R.~Meinsma, and R.~Moschetti, \emph{The {V}erra involution on
  special cubic fourfolds}, Preprint, \url{https://arxiv.org/abs/2610.32952},
  2026.

\bibitem[KKM20]{KKM}
G.~Kapustka, M.~Kapustka, and R.~Moschetti, \emph{Equivalence of {K}3 surfaces
  from {V}erra threefolds}, Kyoto J. Math. \textbf{60} (2020), no.~4,
  1209--1226.

\bibitem[KS18]{KS}
A.~Kuznetsov and E.~Shinder, \emph{Grothendieck ring of varieties, {D}- and
  {L}-equivalence, and families of quadrics}, Selecta Math. (N.S.) \textbf{24}
  (2018), 3475--3500.

\bibitem[Nue17]{Nuer}
H.~Nuer, \emph{Unirationality of moduli spaces of special cubic fourfolds and
  {K3} surfaces}, Algebr. Geom. \textbf{4} (2017), 281--289.

\bibitem[Rei88]{Reider}
I.~Reider, \emph{Vector bundles of rank $2$ and linear systems on algebraic
  surfaces}, Ann. of Math. \textbf{127} (1988), 309--316.

\bibitem[RS19]{RS}
F.~Russo and G.~Staglian\`o, \emph{Congruences of $5$-secant conics and the
  rationality of some admissible cubic fourfolds}, Duke Math. J. \textbf{168}
  (2019), no.~5, 849--865.

\bibitem[RS23]{JEMS}
\bysame, \emph{Trisecant flops, their associated {K3} surfaces and the
  rationality of some cubic fourfolds}, J. Eur. Math. Soc. \textbf{25} (2023),
  no.~6, 2435--2482.

\bibitem[RS26]{DSCF}
\bysame, \emph{Some rational cubic fourfolds containing a plane and their
  associated {K}3 surfaces}, Preprint, \url{https://arxiv.org/abs/2611.40083},
  2026.

\bibitem[Sam26]{Sam}
E.~Sammarco, \emph{The geometry of a {V}erra fourfold through its {P}faffian
  cubic model}, Preprint, \url{https://arxiv.org/abs/2612.06713}, 2026.

\bibitem[Sta22]{GM}
G.~Staglian\`o, \emph{On some families of {G}ushel--{M}ukai fourfolds}, Algebra
  Number Theory \textbf{16} (2022), 1905--1933.

\bibitem[Sta24a]{SFF}
\bysame, \emph{The \emph{SpecialFanoFourfolds} package in \em{Macaulay2}}, J.
  Softw. Algebra Geom. \textbf{14} (2024), no.~1, 111--116.

\bibitem[Sta24b]{Exp}
\bysame, \emph{Explicit computations with cubic fourfolds, {G}ushel--{M}ukai
  fourfolds, and their associated {K3} surfaces}, Exp. Math. \textbf{33}
  (2024), 529--546.

\bibitem[Sta26a]{B22}
\bysame, \emph{Rational surfaces in fourfolds of bidegree $(2,2)$ and their
  associated double planes}, Preprint, 2026.

\bibitem[Sta26b]{SpecialFanoFourfoldsSource}
\bysame, \emph{{\emph{SpecialFanoFourfolds}} -- a {\sc macaulay2} package for
  working with {H}odge-special fourfolds, version~2.8.2}, source code and
  documentation available at
  \url{https://macaulay2.com/doc/Macaulay2/share/doc/Macaulay2/SpecialFanoFourfolds/html/index.html},
  2026.

\bibitem[Sta26c]{SFFExamples}
\bysame, \emph{{\emph{SpecialFanoFourfoldsExamples}}}, archive of examples for
  \emph{SpecialFanoFourfolds}, available at
  \url{https://github.com/giovannistagliano/SpecialFanoFourfoldsExamples},
  2026.

\bibitem[Ver04]{Verra}
A.~Verra, \emph{The {P}rym map has degree two on plane sextics}, The {F}ano
  {C}onference, Univ. Torino, Turin, 2004, pp.~735--759.

\end{thebibliography}

\providecommand{\bysame}{\leavevmode\hbox to3em{\hrulefill}\thinspace}
\providecommand{\MR}{\relax\ifhmode\unskip\space\fi MR }
\providecommand{\MRhref}[2]{%
  \href{http://www.ams.org/mathscinet-getitem?mr=#1}{#2}
}
\providecommand{\href}[2]{#2}

\end{document}